\documentclass[11pt,a4paper]{article}
\usepackage[T1]{fontenc}
\usepackage{lmodern}
\usepackage{amsmath,amssymb,amsthm}
\usepackage[margin=30mm]{geometry}
\usepackage{microtype}
\usepackage{needspace}
\usepackage{tikz}
\usepackage{booktabs}
\usepackage{authblk}

\usepackage[hidelinks]{hyperref}
\newtheorem{theorem}{Theorem}
\newtheorem{corollary}[theorem]{Corollary}
\newtheorem{problem}[theorem]{Problem}
\newtheorem{lemma}[theorem]{Lemma}
\newtheorem{observation}[theorem]{Observation}
\newtheorem{proposition}[theorem]{Proposition}

\newcommand{\abs}[1]{\lvert#1\rvert}
\newcommand{\ege}{S_{\geq 4}}
\newcommand{\SG}{S_{\geq 3}}
\title{On the saturation number for degree-monotone paths}
\author{\v{Z}arko Ran\dj elovi\'c\thanks{Email address: \texttt{zarko.randjelovic@turing.mi.sanu.ac.rs}.}}
\affil{Mathematical Institute of the Serbian Academy of Sciences and Arts, Belgrade, Serbia}
\date{}
\begin{document}
\maketitle
\begin{abstract}
A path in a graph is degree-monotone if the degrees of its vertices are nondecreasing along the
path. The degree-monotone saturation number $h(n,k)$ is the minimum number of edges in a graph on
$n$ vertices containing no degree-monotone path on $k$ vertices, but in which adding any missing
edge creates such a path. We show that $h(n,k)\geq 7n/6-O(1)$ for all $k\geq5$. This bound is
asymptotically sharp for $k=5$, settling a conjecture of Caro, Lauri and Zarb. We also determine the asymptotic value
$h(n,6)=5n/4+O(1)$. Finally, answering a further question of
Caro, Lauri and Zarb, we prove that $h(n,k)\leq 7n/4+O_k(1)$
for every fixed $k\geq2$.
\end{abstract}

\section{Introduction}

For a vertex $v$ of a graph $G$, we write $d_G(v)$
for its degree. A path $v_1\ldots v_k$ in $G$ is called
\emph{degree-monotone} (DM) if
\[
    d_G(v_1)\leq d_G(v_2)\leq\cdots\leq d_G(v_k).
\]
Throughout, we regard DM paths as ordered so that
the degrees of their vertices are nondecreasing.
We use the standard notation $P_k$ for a path on $k$ vertices.
Caro, Lauri and Zarb \cite{CLZpaths,CLZoperations} studied
the maximum order of a DM path and its behaviour
under graph operations. The problem of maximising the number
of edges in a graph containing no DM $P_k$ was recently
revisited by Caro and Tuza \cite{CT}.

Here we are concerned with the corresponding saturation
problem. Recall that a graph is $F$-saturated if it contains
no copy of $F$, but the addition of any missing edge creates
one. The study of the minimum number of edges in such a
graph goes back to Erd\H{o}s, Hajnal and Moon \cite{EHM}
and was developed further by K\'aszonyi and Tuza \cite{KT};
see also the survey \cite{FFS}.

We say that a graph is \emph{$k$-DM-free} if it contains no
DM $P_k$, and \emph{$k$-DM-saturated} if it is $k$-DM-free
but the addition of any missing edge destroys this property.
Following Caro, Lauri and Zarb \cite{CLZsat}, we denote by
$h(n,k)$ the minimum number of edges in a $k$-DM-saturated
graph on $n$ vertices. Note that, unlike in ordinary saturation, the addition of
an edge may create a DM $P_k$ that does not contain the new
edge, since the degrees of its endpoints change.

Caro, Lauri and Zarb \cite{CLZsat} determined $h(n,k)$ for
$k=3,4$ and showed that $h(n,k)\geq n$ for $k\geq4$ and
$n\geq3$. They also obtained the upper bounds
\[
    h(n,5)\leq \frac76n+O(1)
    \qquad\text{and}\qquad
    h(n,6)\leq \frac{13}{7}n+O(1).
\]
They asked whether the general lower bound could be improved
for $k\geq5$, and in particular whether
$h(n,5)=(7/6+o(1))n$ (Problems~6 and~7 of \cite{CLZsat}).
The saturation problem was recently raised again by Caro
and Tuza \cite[Section~6]{CT}.

Our first result gives a uniform improvement to the general
lower bound.

\begin{theorem}\label{general}
For every $k\geq5$ and $n\geq4$, we have
\[
    h(n,k)\geq \frac{7n-4}{6}.
\]
\end{theorem}

Combining Theorem~\ref{general} with the upper bound of
Caro, Lauri and Zarb \cite[Proposition~2.8]{CLZsat}, we
obtain the following corollary, confirming their conjecture.

\begin{corollary}\label{five}
We have
\[
 h(n,5)=\frac76n+O(1).
\]
\end{corollary}

Moreover, we show that $h(6t,5)=7t$ and
$h(6t+1,5)=7t+2$ for every positive integer $t$. We also determine the degree-monotone saturation number
asymptotically for $k=6$.

\begin{theorem}\label{six}
We have
\[
    h(n,6)=\frac54n+O(1).
\]
\end{theorem}

Caro, Lauri and Zarb asked whether there is a linear upper
bound for $h(n,k)$ with a coefficient independent of $k$
(Problem~8 of \cite{CLZsat}). Our final result gives a positive answer to this
question.

\begin{theorem}\label{upper}
For every fixed $k\geq2$, we have
\[
 h(n,k)\leq\frac74n+O_k(1).
\]
\end{theorem}

The rest of the paper is organised as follows. In Section~\ref{sec:general} we establish some structural
properties of $k$-DM-saturated graphs and prove
Theorem~\ref{general}. Moreover, we determine $h(n,5)$ exactly for
$n\equiv 0,1\pmod{6}$. In Section~\ref{sec:six} we develop
stronger structural results for $6$-DM-saturated graphs
and prove Theorem~\ref{six}. In Section~\ref{sec:upper}, we give constructions
establishing the general upper bound in Theorem~\ref{upper}.

During the preparation of this manuscript, we became aware
of an independent preprint by Davoodi~\cite{Davoodi}, which
establishes the same asymptotic results for $k=5,6$ and
obtains stronger general bounds. The results and proofs
presented here were developed independently of that work.

\section{A general lower bound}\label{sec:general}

For a graph $G$, we write $V(G)$ and $E(G)$ for its
vertex set and edge set, respectively, and set
$e(G)=|E(G)|$. We write $\delta(G)$ and $\Delta(G)$
for the minimum and maximum degrees of $G$, respectively.
For disjoint subsets $A,B\subseteq V(G)$, let $e_G(A,B)$
denote the number of edges between $A$ and $B$.
For each $i$, let $S_i$ denote the set of vertices of
degree $i$ in $G$, and let $S_{\geq i}$ denote the set
of vertices of degree at least $i$.

We start with a simple observation which we will use repeatedly.

\begin{observation}\label{obs}
Let $G$ be $k$-DM-free and let $xy$ be a non-edge of $G$. If a DM $P_k$ in $G+xy$ does not contain
the edge $xy$, then at least one of $x$ and $y$ has a neighbour in $G$ of degree exactly one greater
than its own.
\end{observation}
\begin{proof}
Only the degrees of $x$ and $y$ increase, and each increases by one. For a previously non-DM path
not containing $xy$ to become DM, some consecutive pair of vertices must go from decreasing to equal
degrees. The second of these vertices is $x$ or $y$, and the first is a neighbour of degree one
greater in $G$.
\end{proof}

Our first lemma extends the leaf restriction in \cite[Lemma~2.2]{CLZsat} to graphs which need not be connected.

\begin{lemma}\label{leaf}
Let $k\geq5$ and let $G$ be a $k$-DM-saturated graph on at least four vertices. Then $\Delta(G)\geq3$ and
either $\delta(G)\geq2$, or $\delta(G)=1$ and $G$ has
a unique vertex of degree one and a unique vertex
of maximum degree, which are adjacent.
\end{lemma}
\begin{proof}
Suppose first that $\Delta(G)\leq2$. Then every component of $G$ is a path or a cycle. A cycle
component must be a triangle. Indeed, if it has at least four vertices,
adding a chord leaves $G$ $k$-DM-free.

If a component is a path $P_s$, then $s\leq k$, since $P_s$ contains a DM path on $s-1$ vertices
when $s\geq2$. If $3\leq s\leq k-1$, we may join the two endpoints of this path without creating a
DM $P_k$. If $s=k$, join an endpoint to the vertex at distance two from it. In the resulting
component the latter vertex is the unique vertex of degree three, and so the component is still $k$-DM-free

It follows that every component of $G$ is an isolated vertex, an edge or a triangle. Since
$\abs{V(G)}\geq4$, there are at least two components. Joining any two components leaves $G$
$k$-DM-free. Indeed, a path avoiding the new edge lies within a single original component and has at
most three vertices. A DM path using the new edge has at most four vertices. This
is a contradiction, proving that $\Delta(G)\geq3$.

Let $x$ be a vertex of maximum degree. If $y$ is an isolated vertex, then by Observation~\ref{obs}
any DM $P_k$ in $G+xy$ must contain $xy$. But a DM path containing $xy$ has at most two vertices, a
contradiction. Hence $\delta(G)\geq1$.

Now suppose that $y$ is a leaf not adjacent to $x$, and let $z$ be its unique neighbour. We claim
that $G+xy$ contains no DM path on at least four vertices ending at $y$. Indeed, if such a path
exists, let $t_2,t_1,z,y$ be its last four vertices. We have
\[
 d_G(t_2)\leq d_G(t_1)=d_G(z)=2.
\]
Now add the edge $yt_1$ to $G$. In $G+yt_1$, the vertices $y,z,t_1$ form a triangle, with $y$ and
$z$ of degree two and $t_1$ of degree three. Since all neighbours of $t_1$ have degree at most
two, a DM path containing $t_1$ must end there. Thus a DM path containing either $y$ or $z$ is
contained in this triangle. On the other hand, a DM path avoiding $y$ and $z$ is also DM in $G$. Indeed, if
it contains $t_1$, its last edge is $t_2t_1$, and lowering the degree of $t_1$ to two preserves
monotonicity. Hence $G+yt_1$ is $k$-DM-free, a contradiction. We therefore obtain that $G+xy$ has no DM path on at least four vertices ending at $y$.

By saturation, there is a DM $P_k$ in $G+xy$. It must contain $y$, since $x$ was a vertex of maximum
degree in $G$ and raising its degree alone cannot make a path avoiding $y$ DM. If the path contains
$yx$, then that must be its final edge, contradicting our claim about paths ending at $y$. Otherwise, $y$ is
an endpoint of the path, and by the same claim must be its first vertex. Removing $xy$ preserves monotonicity. This gives a DM $P_k$
in $G$, a contradiction.

It follows that every leaf is adjacent to every vertex of maximum degree. Thus if there is a leaf,
the maximum-degree vertex is unique. Finally, if there are two distinct leaves $y$ and $z$, both
adjacent to the unique maximum-degree vertex $x$, then by Observation~\ref{obs} any DM $P_k$ in
$G+yz$ must contain $yz$. But such a path has at most three vertices. Hence there is at most one
leaf, as claimed.
\end{proof}

Our next lemma describes the structure of the subgraph induced
by the vertices of degree two.
\begin{lemma}\label{two}
Let $k\geq5$ and let $G$ be a $k$-DM-saturated graph on at least four vertices. Every component of
$G[S_2]$ is an isolated vertex or an edge.
\end{lemma}
\begin{proof}
Every component of $G[S_2]$ is a path or a cycle. Suppose first that such a component $C$ is a
cycle. Then $C$ is also a component of $G$ and has fewer than $k$ vertices. If $C$ is not a
triangle, adding a chord to it leaves $G$ $k$-DM-free. If $C$ is a triangle, let $v\in V(C)$ and let
$x$ be a vertex of maximum degree. By Lemma~\ref{leaf}, $d_G(x)\geq3$, and by Observation~\ref{obs}
any DM $P_k$ in $G+vx$ must contain $vx$. However, such a path has at most four vertices, which is a contradiction.

Now suppose that a component of $G[S_2]$ is a path on at least three vertices, and let $v$ be an
interior vertex with neighbours $u$ and $w$. Also ,let $x$ be a vertex of maximum degree. By
Observation~\ref{obs}, any DM $P_k$ in $G+vx$ must contain $vx$. Since $x$ is the unique vertex of
maximum degree in $G+vx$, the final edge of this path is $vx$. Since the original neighbours of $v$
have degree two, the vertices preceding $v$ have degree at most two. By Lemma~\ref{leaf} there are
no edges between $S_1$ and $S_2$, so these vertices lie in the same component of $G[S_2]$ as $v$.
Thus at most one of $u$ and $w$ occurs on this path. Replacing $x$ by whichever of $u$ and $w$ does
not occur gives a DM $P_k$ in $G$, a contradiction.
\end{proof}

\Needspace{7\baselineskip}
\begin{lemma}\label{high}
Let $k\geq5$ and let $G$ be a $k$-DM-saturated graph on at least four vertices. Then $G[\SG]$
contains at most one isolated vertex.
\end{lemma}
\begin{proof}
Suppose that $x$ and $y$ are two such isolated vertices. Since all their neighbours in $G$ have
degree at most two, by Observation~\ref{obs} any DM $P_k$ in $G+xy$ must contain $xy$. Moreover,
this must be the last edge of the path. By Lemmas~\ref{leaf} and~\ref{two}, every component of the
graph induced by the vertices of degree at most two is an isolated vertex or an edge. Hence at most
two vertices on a DM $P_k$ can precede the edge $xy$, which is impossible.
\end{proof}

We are now ready to prove Theorem~\ref{general}.

\begin{proof}[Proof of Theorem~\ref{general}]
Let $G$ be a $k$-DM-saturated graph on $n$ vertices,
and let $m=e(G)$. By Lemma~\ref{leaf}, we have
$|S_1|\leq1$, and every vertex of degree one is
adjacent to a vertex of degree at least three.
Counting edges gives
\[
    m=2|S_2|-e(G[S_2])
      +e(G[S_{\geq3}])+|S_1|.
\]
On the other hand, summing the degrees gives
\[
    2m=3n-|S_2|-2|S_1|
       +\sum_{v\in S_{\geq4}}(d_G(v)-3).
\]
Combining these two identities, we obtain
\begin{equation}\label{refined-count}
\begin{aligned}
    6m={}&7n-3|S_1|-1
        +2\sum_{v\in S_{\geq4}}(d_G(v)-3)+\\
        &+\bigl(|S_2|-2e(G[S_2])\bigr)
        +\bigl(2e(G[S_{\geq3}])-|S_{\geq3}|+1\bigr).
\end{aligned}
\end{equation}
The $S_{\geq 4}$ term is clearly nonnegative and by Lemmas~\ref{two} and~\ref{high}, the last two
terms are nonnegative as well. Hence
\[
    6m\geq 7n-3|S_1|-1\geq 7n-4,
\]
as required.
\end{proof}

For $k=5$, the counting argument also gives exact values in two residue classes.

\begin{proposition}\label{five-exact}
For every positive integer $t$,
\[
    h(6t,5)=7t \qquad\text{and}\qquad
    h(6t+1,5)=7t+2.
\]
\end{proposition}
\begin{proof}
First suppose that $n=6t$. From Theorem~\ref{general} we know that $h(n,5)\ge 7t$. For the upper bound let $H$ be the six-cycle with a diameter. By Caro, Lauri and
Zarb~\cite[Theorem~2.5]{CLZsat}, the disjoint
union of $t$ copies of $H$ is $5$-DM-saturated.
Thus $h(n,5)\leq 7t$, and hence $h(6t,5)=7t$.

Now suppose that $n=6t+1$. By Theorem~\ref{general} $h(n,5)\ge 7t+1$, so
suppose for a contradiction that a $5$-DM-saturated graph $G$ has $m=7t+1$ edges.

If $|S_1|=0$, then by \eqref{refined-count},
all three nonnegative terms must vanish. Thus $\Delta(G)=3$, $G[S_2]$
is a perfect matching and
$2e(G[S_3])=|S_3|-1$. Counting the edges between
$S_2$ and $S_3$ gives
\[
    |S_2|=e_G(S_2,S_3)=2|S_3|+1,
\]
a contradiction since $|S_2|$ is even.

Now suppose that $|S_1|=1$, and let $u$ be the
vertex of degree one. By Lemma~\ref{leaf}, there
is a unique vertex $x$ of maximum degree, and
$u$ is adjacent to $x$. If $d_G(x)=3$, then
$m=n$, a contradiction. Hence, by
\eqref{refined-count}, $d_G(x)=4$.

Moreover, every vertex of degree three is adjacent
to $x$. Indeed, suppose that $w\in S_3$ is not
adjacent to $x$. By Observation~\ref{obs}, any
DM $P_5$ in $G+uw$ must use the edge $uw$.
However, the edge $uw$ cannot even be extended to
a DM path on three vertices, which is impossible. 

Thus $e(G[S_{\geq3}])\geq |S_{\geq3}|-1$,
and so by \eqref{refined-count},
\[
    1\geq 2e(G[S_{\geq3}])-|S_{\geq3}|+1
    \geq |S_{\geq3}|-1.
\]
Hence $|S_{\geq3}|\leq2$, so $|S_3|\leq1$
and $|S_2|\geq4$. Thus, there exists a vertex
$v\in S_2$ with no neighbour in $S_3$.
By Observation~\ref{obs}, any DM path in $G+uv$
that was not DM in $G$ must use the edge $uv$.
However, any DM path using $uv$ has at most
three vertices, contradicting the $5$-DM-saturation
of $G$. This proves that $h(n,5)\ge 7t+2$.

For the upper bound, let $H$ be as above and let $J$ be obtained from $K_4$ by subdividing into two parts the three edges incident with one fixed vertex.
We show that the disjoint union of $J$ and
$t-1$ copies of $H$ is $5$-DM-saturated.

Label the vertices of $H$ by $x_1,\ldots,x_6$ where $x_1x_2\ldots x_6$, is the cycle and $x_1x_4$ is the added diameter. In $J$,
label the triangle by $y_1,y_2,y_3$, the fourth vertex by $y_7$, and the subdivision
vertices of edges goint into $y_1,y_2,y_3$ by $y_4,y_5,y_6$, respectively.
Clearly, $J$ contains no DM $P_5$. Up to symmetry,
the missing edges of $J$ are $y_1y_5$, $y_1y_7$
and $y_4y_5$, and adding them gives the DM paths
$y_4y_7y_5y_2y_1$, $y_5y_2y_3y_1y_7$ and
$y_1y_2y_5y_7y_4$, respectively.

If an edge joining $H$ and $J$ is added at
a vertex of degree two, then by symmetry
we may assume that this vertex is $x_2$ in $H$
or $y_4$ in $J$. The paths $x_6x_5x_4x_1x_2$
and $y_2y_3y_1y_4y_7$, respectively, become DM.
Otherwise, both endpoints have degree three
before the addition. By symmetry, the endpoint
in $H$ may be taken to be $x_1$, and the path
$x_2x_3x_4x_1$ can be extended along the new
edge to give a DM $P_5$.

Thus the resulting graph is $5$-DM-saturated
and has $6t+1$ vertices and $7t+2$ edges,
as required.
\end{proof}

\section{The case \texorpdfstring{$k=6$}{k=6}}\label{sec:six}

In this section, $G$ is a $6$-DM-saturated graph on $n$ vertices. To prove the lower bound in
Theorem~\ref{six}, we first show that, unless the desired bound already holds, all but a bounded
number of vertices of degree two have a neighbour of degree three. We then bound the number of edges
from $S_3$ to $S_2$ by examining the components of $G[S_3]$.

\begin{lemma}\label{two-three}
For $n\geq 40$, if $e_G(S_2,S_3)<\abs{S_2}-8$, then
$
e(G)\ge 5n/4-1$.
\end{lemma}
\begin{proof}
 Let $T$ be the set of vertices of degree two which have no neighbour of degree three. By Lemmas \ref{leaf} and \ref{two} $|T|\ge 9$. We first show
that every vertex of $T$ is adjacent to every vertex of maximum degree. Indeed, suppose that $u\in
T$ is not adjacent to a maximum-degree vertex $x$. By Observation~\ref{obs}, any DM $P_6$ in $G+ux$
must contain $ux$, and this must be its last edge. Since $u$ has no neighbour of degree three in
$G$, all vertices preceding $u$ have degree at most two. By Lemmas~\ref{leaf} and~\ref{two}, there
are is at most one such vertex, a contradiction.

If $\Delta(G)=3$, or if $G$ has at least three vertices of maximum degree, then $T$ is empty. If $G$
has precisely two such vertices, every vertex of $T$ is adjacent to both. Two distinct vertices of
$T$ could then be joined without creating a DM $P_6$. Indeed, by Observation~\ref{obs} any new DM $P_6$ must
use the new edge, and can contain at most four vertices, namely its endpoints and the two
maximum-degree vertices.

We may therefore assume that $\Delta(G)\geq4$ and that $G$ has a unique vertex of maximum degree, say
$x$. Note also that at most two vertices of $T$ have a neighbour
of degree two. Otherwise, by Lemma~\ref{two} we could find two nonadjacent such vertices $u$ and
$v$. Each has one neighbour of degree two and its other neighbour is $x$. By Observation~\ref{obs},
any DM $P_6$ in $G+uv$ must use $uv$. Such a path has at most four vertices: at most one vertex of
degree two, followed by $u,v$ and possibly $x$, a contradiction.

Suppose first that there is an edge between $S_2$ and $S_3$. Starting with this edge, construct a
path whose degrees increase by one at each step until we reach a vertex $w$ which has no neighbour
of degree $d_G(w)+1$. Since $G$ is $6$-DM-free, $d_G(w)\leq6$. As $\abs{T}\geq 9$ and at most two
vertices of $T$ have a neighbour of degree two, there is a vertex $u\in T$ which has no neighbour of
degree two and is not adjacent to $w$.

By Observation~\ref{obs}, a DM $P_6$ in $G+uw$ must contain $uw$. As $u$ now has degree three, and
both its original neighbours have degree at least four (a leaf can only be adjacent to a
maximum-degree vertex), this path must start with $uw$, say it is for example $uwz_1z_2z_3z_4$.
Let $v$ be the vertex immediately preceding $w$ in the increasing path used to obtain $w$. Replacing $u$ by $v$
gives a DM $P_6$ in $G$, a contradiction.

It remains to consider the case where there is no edge between $S_2$ and $S_3$ (i.e. $T=S_2$). Let $s=\abs{S_2}$, so that $d_G(x)\geq s$. If $s\leq n/2$, then Lemma~\ref{leaf} gives
\[
 2e(G)\geq3n-s-2\geq\frac52 n-2,
\]
and we are done. Thus we may suppose that $s>n/2$; in particular, for $n\geq 40$ we have $s\geq 20$.
It suffices to show that $2e(G)\geq5s$.

As before we may choose two distinct vertices $u,v\in S_2$ which have no neighbour of degree two. By
Observation~\ref{obs}, a DM $P_6$ in $G+uv$ must use $uv$, and therefore, interchanging $u$ and $v$
if necessary, must have the form
\[
 uvx_1x_2x_3x_4,
 \qquad 4\leq d_G(x_1)\leq d_G(x_2)\leq d_G(x_3)\leq d_G(x_4).
\]
If $d_G(x_1)\geq s-5$, we have
\[
 2e(G)\geq2s+4(s-5)\geq5s,
\]
as required.

Suppose instead that $d_G(x_1)<s-5$. Starting at $x_1$, construct a path whose degrees increase by
exactly one at each step until we reach a vertex $w$ with no neighbour of degree $d_G(w)+1$. Since
this path can be preceded by $v$ in $G$, we have $d_G(w)\leq d_G(x_1)+3<s-2$. Hence there is a
vertex $u'\in S_2$ which has no neighbour of degree two and is not adjacent to $w$. As before, any
DM $P_6$ in $G+u'w$ must start with $u',w$. Replacing $u'$ by the predecessor of $w$ in the
increasing path used to obtain $w$ (or by $v$ if $w=x_1$) gives a DM $P_6$ in $G$, a contradiction.
\end{proof}

We now move to the structure of $G[S_3]$. Say that a component $C$ of $G[S_3]$ is \emph{bad} if
\[
 2e(C)+e_G(V(C),\ege)<2\abs{V(C)}.
\]
Thus a component is bad if and only if it is a tree with at most one edge joining it to a vertex of
degree at least four. We refer to such an edge as an upward edge of $C$. Bad components give too few edges so we want to bound their number. We start by showing that there are
at most three bad components on more than one vertex.

\begin{lemma}\label{non-single}
There are at most three bad components of $G[S_3]$ of order at least two.
\end{lemma}
\begin{proof}
Every bad component is a tree of maximum degree at most three. Moreover, every leaf of this tree has
a neighbour of degree at most two in $G$, since the component has at most one upward edge. Hence a
longest path in such a tree contains at most four vertices (otherwise we could extend it at one end
to obtain a DM $P_6$ in $G$). We note that in the rest of the proof we will frequently use Lemmas \ref{leaf} and \ref{two} (without repeatedly mentioning them) when deducing the maximum number of vertices on DM paths.

First suppose that a bad component is a path. We consider the three possibilities.

If there are two bad components isomorphic to $P_2$, choose a vertex from each having no upward
edge, and join these vertices. By Observation~\ref{obs}, any DM $P_6$ in the resulting graph must
contain the new edge, which must also be the final edge of the path. The path can contain at most one vertex of degree
three and at most two vertices of smaller degree. so the path has at most
five vertices, a contradiction. Thus there is at most one bad $P_2$.

If a bad component is a $P_3$ neither of whose endpoints has an upward edge, we can join its
endpoints. As before, any new DM $P_6$ must end in the new edge. Again, at most one
degree-three vertex in the component, and at most two vertices of smaller degree can be part of such a path.
This is again a contradiction. Thus any bad $P_3$ has an upward edge incident with one of its
endpoints. If there are two such components, we can join their middle vertices. Once again any new
DM $P_6$ must end in the new edge, and again at most one degree-three vertex and two vertices of smaller
degree can precede, a contradiction. Hence there is at most one bad $P_3$.

If a bad component is a $P_4$, denote its vertices in path order by $v_1,v_2,v_3,v_4$. By reversing
this labelling if necessary, we may assume that neither $v_1$ nor $v_3$ has an upward edge. Now join
$v_1$ and $v_3$. By Observation~\ref{obs}, any DM $P_6$ must end in the new edge. Since the two
remaining degree-three vertices of the component, $v_2$ and $v_4$, are nonadjacent, at most one of
them can precede the new edge, and at most two vertices of smaller degree can be part of such a path.
This is a contradiction. Thus there is no bad $P_4$.

Finally, suppose that two distinct bad components contain vertices $v$ and $w$, respectively, of
degree three within their components. Consider adding $vw$. By Observation~\ref{obs}, any DM $P_6$
in $G+vw$ must contain $vw$, and this must be its last edge, say from $v$ to $w$. Since the
component containing $v$ is a tree, at most one of the three original neighbours of $v$ can occur
before $v$ on the path: the portion consisting of vertices of degree three lies in one branch of the
tree (rooted at $v$). Replacing $w$ by any unused neighbour of $v$ therefore gives a DM $P_6$ in
$G$, a contradiction. Thus there is at most one bad component with a vertex of degree three within that component.

Combining the cases gives at most three non-singleton bad components.
\end{proof}

\begin{lemma}\label{single}
Let $s$ be the number of singleton bad components of $G[S_3]$. Then
\[
 s\leq3\abs{S_4}+3.
\]
\end{lemma}
\begin{proof}
A singleton bad component, like other bad components, has at most one upward edge. By Lemma~\ref{high}, at most one such
component has no upward edge.

Suppose that two vertices $x,y$ of degree four each have four neighbours which are singleton bad
components. If we join $x$ and $y$, by Observation~\ref{obs} any new DM $P_6$ must contain $xy$. Since
all original neighbours of $x$ and $y$ have degree three, this must be the final edge of the path. At most one
degree-three vertex and at most two vertices of degree at most two can precede that edge, a
contradiction. Hence at most one vertex of degree four has four neighbours which are singleton bad components. The number of
such components with an upward edge to $S_4$ is therefore at most $3\abs{S_4}+1$.

Now let $u$ be a singleton bad component whose upward neighbour $y$ has degree at least five, and
let $x$ be a vertex of maximum degree. If $x\ne y$, then $ux$ is a non-edge. By
Observation~\ref{obs}, any DM $P_6$ in $G+ux$ must contain $ux$ as its final edge. Since $u$ now has
degree four, it cannot be preceded by $y$ on this path, and at most two vertices of degree at most
two can precede $u$. This is a contradiction. Hence $y$ is the unique vertex of maximum degree.

If there are two such singleton bad components $u$ and $v$, they therefore have the same upward
neighbour $y$. Join $u$ and $v$. By Observation~\ref{obs}, any DM $P_6$ in $G+uv$ must contain $uv$.
But such a path can have at most two vertices of smaller degree preceding $u,v$ and at most one
vertex following them, namely $y$. This is again a contradiction. Thus there is at most one singleton bad
component whose upward neighbour has degree at least five. Summing the three bounds on various types of bad components proves the lemma.
\end{proof}

The lower bound in Theorem~\ref{six} now follows by counting the edges between $S_2$ and $S_3$.

\begin{proof}[Proof of the lower bound in Theorem~\ref{six}]
We may assume that $n\geq 40$. By Lemma~\ref{two-three}, we may
also assume that $e_G(S_2,S_3)\geq\abs{S_2}-8$.

For a component $C$ of $G[S_3]$, summing the degrees of its
vertices gives
\[
 e_G(V(C),S_2)\leq
 3\abs{V(C)}-2e(C)-e_G(V(C),S_{\geq4}).
\]
The right-hand side is at most $\abs{V(C)}$ if $C$ is not bad,
and at most $\abs{V(C)}+2$ otherwise. Moreover, if $C$ is a
singleton bad component with an upward edge, the right hand side is at most
$\abs{V(C)}+1$.

By Lemma~\ref{non-single}, there are at most three non-singleton
bad components, and by Lemma~\ref{high}, there is at most one
singleton bad component without an upward edge. Furthermore,
by Lemma~\ref{single}, there are at most $3\abs{S_4}+3$
singleton bad components. Hence summing $e_G(S_2,V(C))$ over all components of $G[S_3]$ we obtain
\[
 \abs{S_2}-8\leq e_G(S_2,S_3)
 \leq\abs{S_3}+3\abs{S_4}+10,
\]
and consequently
\[
 \abs{S_3}+3\abs{S_{\geq4}}\geq\abs{S_2}-18.
\]

Summing the degrees of the vertices of $G$, we obtain
\begin{align*}
 2e(G)&\geq 2\abs{S_2}+3\abs{S_3}
             +4\abs{S_{\geq4}}+\abs{S_1}\\
 &=\frac{5n}{2}+
 \frac{\abs{S_3}+3\abs{S_{\geq4}}-\abs{S_2}
       -3\abs{S_1}}{2}.
\end{align*}
Since $\abs{S_1}\leq1$ by Lemma~\ref{leaf}, it follows that
\[
 e(G)\geq\frac{5n}{4}-\frac{21}{4},
\]
as required.
\end{proof}

We finish with a construction showing that this lower bound is asymptotically sharp.

\begin{proposition}\label{sixup}
For $n\geq44$, we have $h(n,6)\leq5n/4+165/4$.
\end{proposition}
\begin{proof}
Let $H$ be the graph obtained from two disjoint triangles $A_1A_2A_3$ and $B_1B_2B_3$ by joining
$A_i$ to $B_i$ by a path $A_i a_i b_i B_i$ for each $i=1,2,3$, where all six internal vertices are
distinct (see Figure~\ref{fig:H}). Thus $H$ has twelve vertices and fifteen edges. The vertices
$A_i,B_i$ have degree three and the vertices $a_i,b_i$ have degree two.

\begin{figure}[htbp]
\centering
\begin{tikzpicture}[x=0.95cm,y=0.66cm, every node/.style={font=\small}]
\foreach \i in {1,2,3}{
  \coordinate (A\i) at ({2.2*(\i-1)},2);
  \coordinate (a\i) at ({2.2*(\i-1)},0.9);
  \coordinate (b\i) at ({2.2*(\i-1)},-0.2);
  \coordinate (B\i) at ({2.2*(\i-1)},-1.3);
  \draw (A\i)--(a\i)--(b\i)--(B\i);
}
\draw (A1)--(A2)--(A3) (B1)--(B2)--(B3);
\draw (A1) to[out=75,in=105,looseness=0.85] (A3);
\draw (B1) to[out=-75,in=-105,looseness=0.85] (B3);
\foreach \i in {1,2,3}{
  \fill (A\i) circle (2.1pt) node[above left=1pt] {$A_\i$};
  \fill (B\i) circle (2.1pt) node[below left=1pt] {$B_\i$};
  \fill (a\i) circle (2.1pt) node[right=3pt] {$a_\i$};
  \fill (b\i) circle (2.1pt) node[right=3pt] {$b_\i$};
}
\end{tikzpicture}
\caption{The graph $H$. The three matching edges of a triangular prism have each been subdivided in three parts.}
\label{fig:H}
\end{figure}
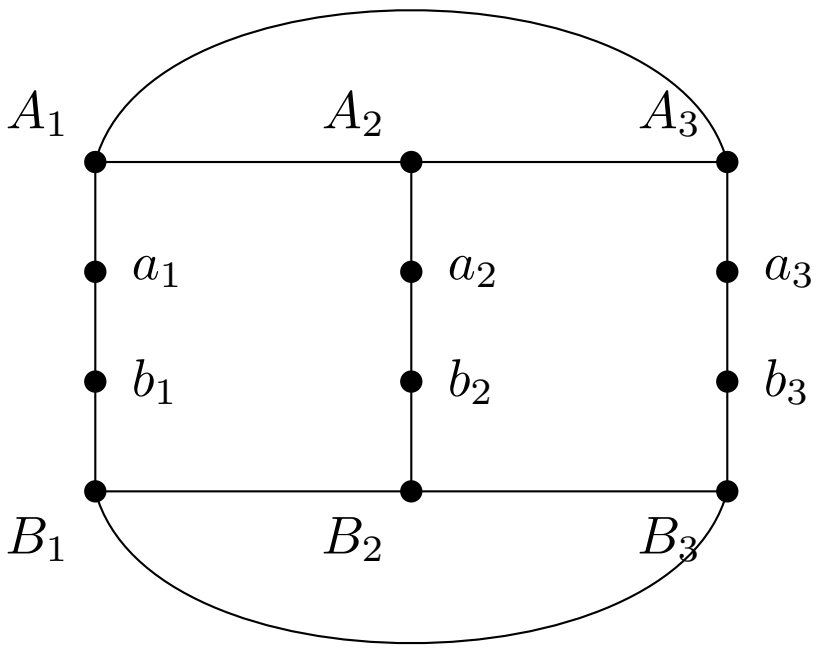

Clearly $H$ is $6$-DM-free since a DM path can contain at most two degree-two vertices followed by at
most three degree-three vertices from one triangle. Also, $K_5$ is $6$-DM-free. We claim that any
disjoint union of copies of $H$ and $K_5$ is $6$-DM-saturated.

It suffices to check the addition of edges within one copy of $H$, between two copies of $H$,
between a copy of $H$ and a copy of $K_5$, and between two copies of $K_5$. The last case is obvious. For the other cases, we use the symmetries of $H$ obtained by simultaneously
permuting the three indices and interchanging the two triangles (and $a_i$ with $b_i$). The possible
edges, up to these symmetries, and an explicit DM $P_6$ resulting from each addition are listed in
Table~\ref{tab:witness}. Here primes denote a second copy of $H$, and $q$ is a vertex of a copy of
$K_5$. The degrees are taken after the indicated edge has been added.

\begin{table}[htbp]
\centering
\small
\setlength{\tabcolsep}{7pt}
\begin{tabular}{@{}lll@{}}
\toprule
Edge added & DM path & Degree sequence\\
\midrule
$A_1B_1$ & $a_2 b_2 B_2 B_3 B_1 A_1$ & $2,2,3,3,4,4$\\
$A_1B_2$ & $a_1 b_1 B_1 B_3 B_2 A_1$ & $2,2,3,3,4,4$\\
$A_1a_2$ & $b_3 a_3 A_3 A_2 a_2 A_1$ & $2,2,3,3,3,4$\\
$A_1b_1$ & $a_3 b_3 B_3 B_2 B_1 b_1$ & $2,2,3,3,3,3$\\
$A_1b_2$ & $a_3 b_3 B_3 B_1 B_2 b_2$ & $2,2,3,3,3,3$\\
$a_1a_2$ & $b_3 a_3 A_3 A_2 A_1 a_1$ & $2,2,3,3,3,3$\\
$a_1b_2$ & $b_3 a_3 A_3 A_2 A_1 a_1$ & $2,2,3,3,3,3$\\
\midrule
$A_1A'_1$ & $b_2 a_2 A_2 A_3 A_1 A'_1$ & $2,2,3,3,4,4$\\
$a_1A'_1$ & $b_2 a_2 A_2 A_3 A_1 a_1$ & $2,2,3,3,3,3$\\
$a_1a'_1$ & $b_2 a_2 A_2 A_3 A_1 a_1$ & $2,2,3,3,3,3$\\
\midrule
$A_1q$ & $b_3 a_3 A_3 A_2 A_1 q$ & $2,2,3,3,4,5$\\
$a_1q$ & $b_3 a_3 A_3 A_2 A_1 a_1$ & $2,2,3,3,3,3$\\
\bottomrule
\end{tabular}
\caption{A DM $P_6$ for all possible types of added edges $H$ and $K_5$.}
\label{tab:witness}
\end{table}

Now, since 12 and 5 are coprime, for every $n\geq44$ we may write $n=12r+5t$ with $r,t$ nonnegative
integers and $t\leq11$. Indeed, choose $t\in\{0,\ldots,11\}$ with $5t\equiv n\pmod{12}$; then
$n-5t\geq -11$, so $r\geq0$. Taking $r$ copies of $H$ and $t$ copies of $K_5$, we obtain a
$6$-DM-saturated graph with
\[
 15r+10t=\frac54n+\frac{15}{4}t\leq\frac54n+\frac{165}{4}
\]
edges, completing the proof of Proposition~\ref{sixup}. This also finishes the proof of Theorem~\ref{six}.
\end{proof}

\section{A general upper bound}\label{sec:upper}

We now prove Theorem~\ref{upper}. The main construction consists of two families of regular
subgraphs joined by a matching. We use two instances of the construction, with different orders,
to ensure that every sufficiently large $n$ can be obtained.

\begin{figure}[htbp]
\centering
\begin{tikzpicture}[
    x=.95cm,y=1cm,
    every node/.style={font=\small},
    line cap=round,
    match/.style={draw=black!55,densely dashed,line width=.65pt}]

\foreach \i in {1,2,3,4}{
  \foreach \j in {1,2,3}{
    \coordinate (a-\i-\j) at
      ({3.05*(\i-1)+.8*(\j-1)},0);
    \coordinate (b-\j-\i) at
      ({4.2*(\j-1)+.8*(\i-1)},2.4);
  }
}

\foreach \i in {1,2,3,4}{
  \foreach \j in {1,2,3}{
    \draw[match] (a-\i-\j)
      .. controls +(0,1) and +(0,-1) ..
      (b-\j-\i);
  }
}

\foreach \j in {1,2,3}{
  \draw (b-\j-1)--(b-\j-2)--(b-\j-3)--(b-\j-4);
  \draw (b-\j-1) to[bend left=45] (b-\j-3);
  \draw (b-\j-2) to[bend left=45] (b-\j-4);
  \draw (b-\j-1) to[bend left=60] (b-\j-4);
  \node at ({4.2*(\j-1)+1.2},3.65) {$Q_\j$};
  \foreach \i in {1,2,3,4}{
    \fill (b-\j-\i) circle (2.5pt);
  }
}

\foreach \i in {1,2,3,4}{
  \draw (a-\i-1)--(a-\i-2)--(a-\i-3);
  \draw (a-\i-1) to[bend right=45] (a-\i-3);
  \node at ({3.05*(\i-1)+.8},-.75) {$D_\i$};
  \foreach \j in {1,2,3}{
    \filldraw[fill=white,draw=black]
      (a-\i-\j) circle (2.5pt);
  }
}

\end{tikzpicture}
\caption{The graph $H_4$ for $k=8$. The four lower triangles
and the three upper cliques are joined by a matching,
shown by dashed edges.}
\label{fig:upper}
\end{figure}
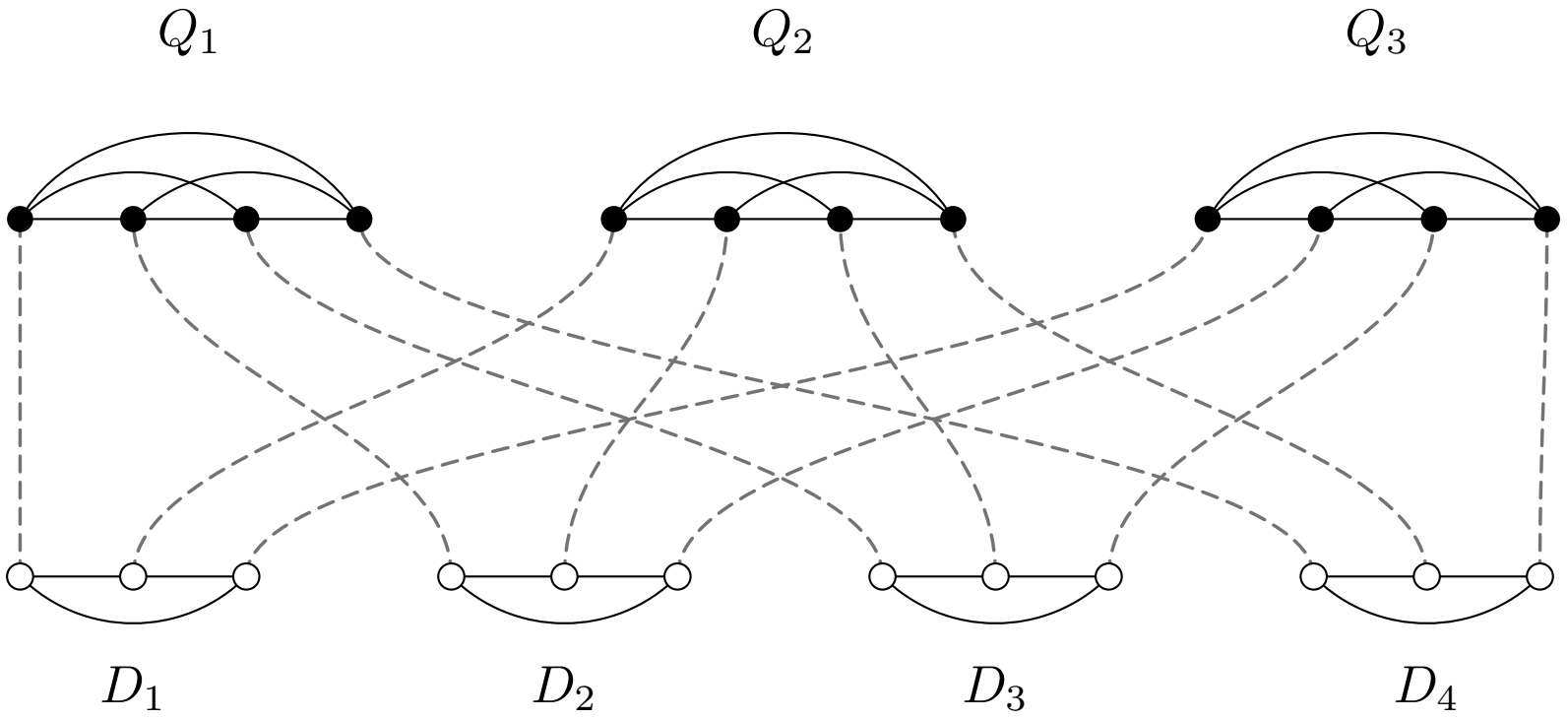

Let $r\in\{4,6\}$ and $L=k-r-1$, and suppose that there exists a Hamiltonian $(r-2)$-regular
graph on $L$ vertices. Take $r$ disjoint copies $D_1,\ldots,D_r$ of such a graph, with
$V(D_i)=\{a_{i1},\ldots,a_{iL}\}$, and $L$ disjoint copies $Q_1,\ldots,Q_L$ of $K_r$, with
$V(Q_j)=\{b_{j1},\ldots,b_{jr}\}$. Join $a_{ij}$ to $b_{ji}$ for each $i,j$, and denote the
resulting graph by $H_r$. Thus each $D_i$ has precisely one matching edge to each $Q_j$. We refer to the graphs $D_1,\ldots,D_r$ as the lower graphs
and to $Q_1,\ldots,Q_L$ as the cliques.
Figure~\ref{fig:upper} illustrates the construction for $r=4$ and $L=3$.

Every vertex in a $D_i$ has degree $r-1$ in $H_r$, and every vertex in a $Q_j$ has degree $r$.
Consequently, a DM path can visit vertices of at most one $D_i$, followed by vertices of at most
one $Q_j$. In particular, $H_r$ is $k$-DM-free, since $L+r=k-1$. Note also that every vertex in a
$Q_j$ is the last vertex of some DM $P_{k-1}$. Indeed we can use a spanning path of a $D_i$ ending at a vertex matched to a different vertex of $Q_j$. We have
\[
 |V(H_r)|=2rL,\qquad e(H_r)=\frac{rL(r-2)}2+\frac{rL(r-1)}2+rL
 =\frac{rL(2r-1)}2.
\]
In particular, $e(H_r)=(2r-1)|V(H_r)|/4$.

\begin{lemma}\label{upper-blocks}
For fixed $k\geq8$, any disjoint union of copies of the graphs $H_r$ defined above, $K_{k-1}$, and $K_k$ with
one edge removed is $k$-DM-saturated.
\end{lemma}
\begin{proof}
First consider adding a non-edge within a copy of $H_r$. We distinguish three cases, according to
the degrees of the endpoints.

If both endpoints belong to cliques, they lie in distinct cliques. Take a DM $P_{k-1}$ ending at
one endpoint and extend it along the new edge. The resulting $P_k$ is clearly DM.

Suppose next that both endpoints, say $u$ and $v$, belong to the lower graphs $D_i$. Their degrees
increase to $r$. If they lie in different lower graphs, take a spanning path in the lower graph
containing $u$, ending at $u$. Continue to $v$ and then through all $r$ vertices of the clique
containing the matched neighbour of $v$. This gives a DM $P_k$. If they lie in the same $D_i$,
let $Q_j$ contain the matched neighbour of $u$. Take a spanning path of a different lower graph
ending at its vertex matched to $Q_j$, and traverse all of $Q_j$, ending at the matched neighbour
of $u$, then go to $u$. Again, this gives a DM $P_k$.

Finally, suppose that the new edge joins a lower vertex $u$ to a clique vertex $v$. Let $Q_j$
contain the matched neighbour of $u$. If $v\notin V(Q_j)$, then we obtain a DM $P_k$ by traversing
a spanning path of a different lower graph, then all of $Q_j$, and finally $u$, as in the previous
case. If $v\in V(Q_j)$, take a spanning path of a lower graph different from the one containing
$u$, ending at a vertex matched to a vertex of $Q_j\setminus\{v\}$ other than the matched neighbour
of $u$ (here we used $r\ge 3$). Traverse the $r-1$ vertices of $Q_j\setminus\{v\}$, ending at the matched neighbour of $u$,
and then go to $u$ and then $v$. We obtain a DM path with $L+(r-1)+2=k$ vertices. This proves saturation within each $H_r$.

It remains to check edges within and between the other blocks, and edges between different copies
of $H_r$. Write $F$ for $K_k$ with a missing edge. Clearly $F$ is $k$-DM-free, since its two
vertices of degree $k-2$ are nonadjacent. Adding the missing edge creates a DM $P_k$. Also $K_{k-1}$ is $k$-DM-free.

Now add an edge between distinct blocks. If an endpoint is in a lower graph of an $H_r$, its
new degree is $r$, and as before a spanning path through a different lower graph and the appropriate
clique, ending at this endpoint, gives a DM $P_k$ entirely within that block. Similarly, if an
endpoint is one of the two vertices of degree $k-2$ in a copy of $F$, its degree increases to $k-1$, giving a DM $P_k$ in $F$.

In all remaining cases, both endpoints are vertices of maximum degree in their respective
blocks. Each is the last vertex of a DM $P_{k-1}$ within its own block. This was observed above
for $H_r$, it is immediate for $K_{k-1}$, and for $F$ this is also clear since we can start at one of its vertices of degree
$k-2$ and traverse the degree $k-1$ vertices ending at the desired vertex. Take a DM $P_{k-1}$ ending at the endpoint of
smaller degree of the added edge (either if equal). It remains DM when the degrees of the endpoints increase by
one, and adding the other endpoint produces a DM $P_k$.
\end{proof}

We are now ready to prove Theorem~\ref{upper}.

\begin{proof}[Proof of Theorem~\ref{upper}]
For $2\leq k\leq7$, the result follows from Theorem~\ref{six} and the bounds in \cite{CLZsat}
(in particular, $h(n,7)\leq5n/3+O(1)$). Thus we may assume that $k\geq8$.

We take $H_4$ with each of its four lower graphs a cycle of order $k-5$. Its order is
$N=8(k-5)$ and it has $7N/4$ edges. By Lemma~\ref{upper-blocks}, disjoint unions of copies of
$H_4$ and the auxiliary blocks described below are $k$-DM-saturated.

If $k$ is even, use $K_{k-1}$ as the auxiliary block. Its order is coprime to $N$, since
\[
 \gcd(8(k-5),k-1)=\gcd(32,k-1)=1.
\]
If $k$ is odd and $5\nmid k$, use $F=K_k-ab$. In this case $\gcd(N,k)=\gcd(5,k)=1$.

Finally, if $k$ is odd and $5\mid k$, then $k\geq15$. In addition to $F$, use $H_6$ with each
of its six lower graphs being $C_{k-7}^2$ (the square of a cycle of order $k-7$). This is a Hamiltonian $4$-regular
graph, since $k-7>5$. The order of $H_6$ is $12(k-7)$, and
\[
 \gcd(8(k-5),k,12(k-7))=\gcd(5,12(k-7))=1.
\]

In each case the orders of the available blocks have greatest common divisor one. In particular,
each residue class modulo $N$ can be represented by a nonnegative integer combination of the
orders of the auxiliary blocks. Indeed, their residues generate $\mathbb{Z}/N\mathbb{Z}$, and negative
coefficients can be replaced by nonnegative ones modulo $N$. For each residue class fix one such
combination. For every sufficiently large $n$, take the corresponding auxiliary blocks and
fill the remaining vertices with copies of $H_4$. Since $k$ is fixed, the number of vertices and
edges in the auxiliary blocks is bounded in terms of $k$. All other vertices belong to copies
of $H_4$, of density $7/4$. We obtain a $k$-DM-saturated graph with at most
$7n/4+O_k(1)$ edges, as desired.
\end{proof}

\section{Concluding remarks}

We have obtained a uniform improvement to the lower bound
of Caro, Lauri and Zarb for all $k\geq5$, and determined
$h(n,k)$ asymptotically for $k=5,6$. It would be interesting
to extend these results to larger values of $k$. We therefore
pose the following general problem.

\begin{problem}
For every fixed $k$, does the limit
\[
    \lim_{n\to\infty}\frac{h(n,k)}{n}
\]
exist? If so, determine its value.
\end{problem}

Even for $k=5,6$, our results leave the problem of
determining $h(n,k)$ exactly still open. It would be interesting to determine $h(n,5)$
exactly in the remaining four residue classes
modulo six, as well as $h(n,6)$ for general $n$.

\end{document}